\documentclass[11pt,a4paper]{article}
\usepackage[T1]{fontenc}
\usepackage{lmodern,amsmath,amssymb,amsthm,microtype}
\usepackage[textwidth=159mm,textheight=246mm]{geometry}
\usepackage[hidelinks]{hyperref}
\hypersetup{pdftitle={The optimal lattice packing-covering in dimension six},pdfauthor={Sven Ahrend and Achill Schürmann}}
\newtheorem*{theorem}{Theorem}
\newtheorem{lemma}{Lemma}
\newtheorem*{corollary}{Corollary}
\newcommand{\Z}{\mathbb Z}
\newcommand{\R}{\mathbb R}
\newcommand{\Del}{\operatorname{Del}}
\newcommand{\pc}{L_6^{\mathrm{pc}}}
\newcommand{\one}{\mathbf 1}
\newcommand{\gstar}{\gamma_*}
\title{The optimal lattice packing-covering in dimension six}
\author{Sven Ahrend and Achill Sch\"urmann}
\date{}
\makeatletter
\renewcommand{\maketitle}{\begin{center}
  {\LARGE\@title\par}\vspace{0.6em}{\large\@author\par}
\end{center}}
\makeatother
\begin{document}
\setlength{\abovedisplayskip}{6pt plus 2pt minus 2pt}
\setlength{\belowdisplayskip}{6pt plus 2pt minus 2pt}
\setlength{\belowdisplayshortskip}{4pt plus 2pt minus 1pt}
\maketitle
\begin{abstract}
We prove that the Sch\"urmann--Vallentin lattice $\pc$ is, up to similarity, the
unique six-dimensional lattice with the smallest packing-covering ratio,
$2\sqrt{2\sqrt{798}-56}=1.41108\ldots$.
The proof is computer-assisted.
Following Garber's recent proof for the thinnest lattice covering, we show by
rational linear inequalities that the Delone triangulation of any competing
lattice refines the Delone subdivision of $E_6^*$.
Among these refinements, inequalities at triangle centroids leave a single orbit
of triangulations with ratio below $\sqrt2$.
On this orbit one Delone simplex gives the bound and the equality case.
The certificates and the programs that check them are provided as ancillary
files.
\end{abstract}
\noindent\textit{MSC 2020:} 11H31, 52C17, 11H55.\quad
\textit{Keywords:} packing-covering, lattices, Delone triangulations, exact
certificates.

\section{Introduction}

For a positive definite form $Q$ on $\R^n$, write $Q[v]=v^\mathsf TQv$.
Let $\lambda(Q)$ be the minimum of $Q$ on nonzero vectors of $\Z^n$, and let
$\mu(Q)$ be the squared covering radius of $\Z^n$ in the $Q$-metric.
Thus the packing radius is $\sqrt{\lambda(Q)}/2$ and the covering radius is
$\sqrt{\mu(Q)}$. We write $\Del(Q)$ for the Delone subdivision of $\Z^n$
defined by $Q$. The packing-covering ratio is
$\gamma(Q)=2\sqrt{\mu(Q)/\lambda(Q)}$. For a lattice $L$ with Gram form $Q$
we write $\gamma(L)=\gamma(Q)$.
We refer the interested reader to the second author's
monograph~\cite{Sch} for further background on these notions.

The lattice packing-covering problem asks to minimize $\gamma(L)$ among
all full-rank lattices $L$ in $\R^n$. The ratio is invariant under
similarities, so the problem has no prescribed density or scale.
It is trivial in dimension one and was previously solved in dimensions
two and three by Ryshkov \cite{Rys}, and in dimensions four and five by
Horv\'ath \cite{Hor4,Hor5}; see also the computational treatment in
\cite{SV}. Without the lattice restriction, the optimum is known only up to
dimension three; see \cite{Rys} for dimension two and B\"or\"oczky \cite{Bor}
for dimension three.
For the lattice records known before 2009 in dimensions six
through eight, see \cite[Table~5, p.~15]{Sch}. They include $\pc$, discovered
in 2004 and published in \cite{SV}. All three records remained the best known through
2025. In 2026, Li and Zong \cite{LZ}
constructed lattices with small packing-covering ratios in dimensions
seven through ten, in particular improving the value for $E_8$.
The first author and Mathieu Dutour Sikiri\'c \cite{AD}
give new records for periodic sets in dimensions five, six and seven.
We settle the lattice case in dimension six.

\begin{theorem}
\hypertarget{th:main}{}Every six-dimensional lattice $L$ satisfies
\[
 \gamma(L)\ \ge\
 \gstar:=2\sqrt{2\sqrt{798}-56}=\sqrt{8\sqrt{798}-224}=1.41108124\ldots,
\]
with equality precisely for lattices similar to $\pc$.
\end{theorem}

\begin{corollary}
In dimension six there exists a non-lattice periodic point set whose
packing-covering ratio is strictly smaller than that of every lattice.
\end{corollary}

A periodic point set $X\subset\R^n$ is a finite union of
translates of a full-rank lattice. The packing-covering ratio
is defined as in the lattice case.
The corollary follows from \hyperlink{th:main}{the theorem} and a construction of 
the first author and Mathieu Dutour Sikiri\'c \cite[Section~7, Tables~4 and~6]{AD}.
Their construction gives a two-periodic point set with packing-covering ratio
$1.4090378\ldots<\gstar$.

The second author and Frank Vallentin found $\pc$, computed
$\gamma(\pc)=\gstar$ and proved local optimality \cite[Theorem~11.10]{SV}.
Lemma~\ref{lem:coords} identifies $\pc$ as a member of the family
$D_6^+(\alpha)$ of \cite{CKS}.
The contribution of this note is the lower bound and the uniqueness.

Before writing this note, we had worked on the global bound with
C-types \cite{AS}, an approach that also applies to the covering problem solved
by Garber.
After the appearance of \cite{Gar} on 21 November 2026, we
combined our arguments and his method to create this note.
The present proof does not depend on \cite{AS}.

Garber's proof for the covering density of $L_6^{\mathrm c}$
\cite[\S\S7--9]{Gar} rests on the following geometric argument: two simplices
sharing a facet of a particular type force a cell of $\Del(E_6^*)$, which in
turn determines its neighbours.
Garber excludes the other local configurations by bounds on $\det Q$, which suit
the covering density. His statements assume a generic form, that is, one whose Delone subdivision is a
triangulation, with $\det Q>4.395397$ at covering radius one. This fails for $\pc$ itself,
whose determinant at covering radius one is $4.2235\ldots$, so his results
cannot be quoted here. We prove their analogues under a lower bound for
$\lambda(Q)$, by rational linear inequalities in $Q$
(Sections~\ref{sec:simplices}--\ref{sec:recognition}), and indicate the
corresponding statement of \cite{Gar} at each step. Where his deductions carry
over we repeat them briefly, because the statements they start from are
different.

Lemma~\ref{lem:words} in Section~\ref{sec:words}
then shows that the Delone triangulations that refine $\Del(E_6^*)$ and belong
to some $Q$ with $\gamma(Q)<\sqrt2$ form a single orbit under the
isometries of $E_6^*$.
In Section~\ref{sec:simplex} we prove the bound and the equality case
on this orbit by averaging a moment inequality for one simplex over a group
of order $1920$.
Section~\ref{sec:outlook} gives the Gram matrix of a seven-dimensional lattice
with a smaller packing-covering ratio than the previous record.

Three programs check the certificates of
Sections~\ref{sec:types}--\ref{sec:words}. They are in the ancillary files,
with a description of the data. The refinement verifier also checks
that the simplex used in Section~\ref{sec:simplex} belongs to the selected
triangulation.

\smallskip
\noindent\textit{AI disclosure.}
We used AI assistance in deriving the reductions, in constructing the certificates
and the programs that check them, and throughout the drafting and revision of this
note. We have checked all statements and proofs, and the responsibility for them
is ours. We have reworked the text that was drafted with AI assistance, streamlining
the proofs and expanding the explanations, and are satisfied with its content;
suggestions from readers for further improvement are highly appreciated.

\section{Unimodular simplices}\label{sec:simplices}

We first show that all full-dimensional Delone cells of a sufficiently good
packing-covering lattice in dimension six are unimodular simplices.
The proof also introduces a moment inequality that we will use throughout.

Suppose that a six-dimensional lattice has Gram form $Q$ and is at least
as good as $\pc$, that is, $\gamma(Q)\le\gstar$. Our goal is to show that
this lattice must be similar to $\pc$. Normalize $Q$ by scaling so that
$\mu(Q)=1$. Then
\begin{equation}\label{eq:cut}
 \lambda(Q)\ge 4/\gstar^2=1+\sqrt{57/56}>452/225>2 .
\end{equation}
For the equality, put $s=\sqrt{798}$. Then $\gstar^2=8(s-28)$ and
$(s-28)(s+28)=14$, so $4/\gstar^2=(s+28)/28=1+\sqrt{798}/28=1+\sqrt{57/56}$.
The middle inequality is close but strict: after subtracting $1$ and squaring,
it is equivalent to
$57\cdot225^2=2885625>2885624=56\cdot227^2$.
The normalization $\mu(Q)=1$ and the two lower bounds for $\lambda(Q)$
in \eqref{eq:cut} will be used in several sections. The rational
$452/225$ is the threshold used by the local recognition certificates.

For $x,y\in\R^6$ write $\langle x,y\rangle_Q=x^\mathsf TQy$ and
$\|x\|_Q=\sqrt{Q[x]}$. Without a subscript, $\|\cdot\|$ denotes the
ordinary Euclidean norm. Let $S$ be a simplex with vertices
$v_0,\ldots,v_k$, where $0\le k\le6$. Let $c$ be its $Q$-circumcentre
in its affine hull, and $r^2$ its squared $Q$-circumradius.
Choose real affine weights $a_0,\ldots,a_k$ with $\sum_i a_i=1$, and put
$p=\sum_i a_iv_i$. Define the (possibly signed)
\emph{second~moment} about $p$
(cf.\ \cite[\S23]{RB} and \cite[\S10]{SV} for equal weights) by
\begin{equation}\label{eq:moment}
 M_Q(a):=\sum_i a_iQ[v_i-p]=r^2-Q[p-c].
\end{equation}
To obtain the identity, expand $v_i-c=(v_i-p)+(p-c)$ and
take the weighted sum. The mixed term vanishes since $\sum_i a_i(v_i-p)=0$, and
$\sum_i a_iQ[v_i-c]=r^2$.

In particular, $M_Q(a)\le r^2$, with equality when $p=c$. Thus
$r^2=\sup_a M_Q(a)$, attained at the barycentric weights of $c$.
For a full-dimensional Delone simplex we have $r^2\le\mu(Q)$, hence
$M_Q(a)\le\mu(Q)$. The same holds for weights supported on a
face of a full-dimensional Delone simplex, since they extend by zero to weights
on all of its vertices. For fixed vertices and
weights the inequality $M_Q(a)\le1$ is linear in $Q$ when $\mu(Q)=1$.

\begin{lemma}[cf.\ {\cite[Lemmas~6.1 and~6.2]{Gar}}]\label{lem:simp}
If $\mu(Q)=1$ and $\lambda(Q)>2$, every full-dimensional Delone cell of $Q$ is a
unimodular simplex, that is, a simplex whose vertex differences generate $\Z^6$.
\end{lemma}
\begin{proof}
(i) \emph{Simpliciality.} A full-dimensional Delone cell is
the convex hull of the lattice points on an empty sphere. Translate its centre
to the origin. Write $p_i$ for the vertices and $r$ for the radius in the
$Q$-metric. Thus $\|p_i\|_Q^2=r^2\le\mu(Q)=1$. For distinct vertices,
$p_i-p_j$ is a nonzero lattice vector, so $Q[p_i-p_j]\ge\lambda(Q)>2$.
It follows that
\[
 \langle p_i,p_j\rangle_Q
 =\tfrac12(\|p_i\|_Q^2+\|p_j\|_Q^2-\|p_i-p_j\|_Q^2)
 =r^2-\tfrac12Q[p_i-p_j]<0 .
\]
If the vertices were affinely dependent, we could write the same point
$x$ as two convex combinations of disjoint sets of vertices. Indeed,
separate the positive and negative coefficients in an affine dependence
and divide by their common absolute sum. Taking the inner product of
the two expressions for $x$ yields $\|x\|_Q^2<0$, because all the mixed
inner products are negative. This is impossible. Hence the cell is a
simplex with seven vertices.

\smallskip\noindent
(ii) \emph{Volume bound.} Let $V$ be the normalized volume
of the simplex, that is, the index in $\Z^6$ of the lattice generated by its
vertex differences. Choose $A$ with $Q=A^\mathsf TA$. In Euclidean coordinates
$w_i=Ap_i$, put $\bar w=\frac17\sum_i w_i$ and let
\[
 M=\sum_i(w_i-\bar w)(w_i-\bar w)^\mathsf T
\]
be the inertia matrix (the unnormalized matrix of second moments).
For the standard simplex $0,e_1,\ldots,e_6$, this matrix is
$I-\tfrac17J$, with $J$ the all-ones matrix. Its determinant is $1/7$.
The Euclidean simplex with vertices $w_i$ is an affine image of the
standard simplex. The linear part has determinant of absolute value
$V\sqrt{\det Q}$. Consequently
\[
 \det M=V^2\det Q/7,\qquad
 \operatorname{tr}M=\sum_i\|w_i\|^2-7\|\bar w\|^2\le7r^2\le7.
\]
These estimates appear in \cite[Lemmas~5.4 and~5.5]{Gar}; we have
included their short proofs. Hermite's constant in dimension six,
$(64/3)^{1/6}$ \cite{Bli}, gives
$\det Q\ge3\lambda(Q)^6/64>3$. The arithmetic--geometric mean
inequality applied to the six positive eigenvalues of $M$ gives
\[
 \frac{V^2\det Q}{7}=\det M
 \le\left(\frac{\operatorname{tr}M}{6}\right)^6
 \le\left(\frac76\right)^6.
\]
Hence $V^2<7(7/6)^6/3\approx5.88<6$, so $V\le2$.

\smallskip\noindent
(iii) \emph{Excluding index two.} Suppose $V=2$, and let
$L'$ be the lattice generated by the vertex differences.
Choose $u\in\Z^6\setminus L'$. Since $2u\in L'$, we can write
\[
 2u=\sum_{i=0}^6 d_i p_i,\qquad d_i\in\Z,\qquad\sum_i d_i=0.
\]
For example, express $2u$ as an integral combination of $p_i-p_0$
for $i=1,\ldots,6$, and take $d_0=-\sum_{i=1}^6d_i$.
Let $I$ consist of the indices for which $d_i$ is odd. This set is
nonempty, since otherwise $u\in L'$. Its size $m$ is even because
$\sum_i d_i=0$. There are seven vertices, so $m\in\{2,4,6\}$.

For any signs $\varepsilon_i\in\{-1,1\}$ on $I$ with
$\sum_{i\in I}\varepsilon_i=0$, put
$w=\frac12\sum_{i\in I}\varepsilon_i p_i$. Extend the signs by zero
outside $I$. Then $u-w=\frac12\sum_i(d_i-\varepsilon_i)p_i$ is in $L'$:
its coefficients are integral and sum to zero. Thus $w\in u+L'$ is a
nonzero lattice vector.

Choose the signs uniformly among all $\binom{m}{m/2}$ balanced choices.
By symmetry $\mathbb E[\varepsilon_i\varepsilon_j]$ has a common value
$\eta$ for $i\ne j$. Squaring the zero-sum condition gives
\[
 0=\mathbb E\left(\sum_{i\in I}\varepsilon_i\right)^2
   =m+m(m-1)\eta,
 \qquad\text{so}\qquad \eta=-\frac1{m-1}.
\]
Using $\varepsilon_i^2=1$ we therefore obtain
\begin{align*}
 4\mathbb E\|w\|_Q^2
 &=\sum_{i\in I}\|p_i\|_Q^2
   -\frac{2}{m-1}\sum_{\substack{i<j\\i,j\in I}}
       \langle p_i,p_j\rangle_Q\\
 &=\frac{m\sum_{i\in I}\|p_i\|_Q^2
          -\|\sum_{i\in I}p_i\|_Q^2}{m-1}.
\end{align*}
Since $\|p_i\|_Q^2=r^2\le1$, it follows that
\[
 \mathbb E\|w\|_Q^2\le\frac{m^2}{4(m-1)}\le\frac95<\lambda(Q).
\]
At least one of the balanced choices therefore gives a nonzero lattice
vector with squared length smaller than $\lambda(Q)$, a contradiction.
Hence $V=1$.
\end{proof}

\section{Facet types and linear inequalities}\label{sec:types}

We study $\Del(Q)$ locally by taking two simplices that
share a facet. After putting one unimodular simplex in standard coordinates,
we define the facet type by sorting the coordinates of the neighbour's
opposite vertex. The covering radius bound and the inertia matrix restrict
this vertex to a finite list, which we narrow further by comparing the edges
modulo $2$. The packing and covering bounds and the empty-sphere condition
give linear inequalities in $Q$ and $\lambda(Q)$. For each type we exclude,
a nonnegative rational combination gives an upper bound on $\lambda(Q)$ that
contradicts $\lambda(Q)>2$ at covering radius one. Three facet types remain.
In Section~\ref{sec:recognition} we apply the same inequalities to
configurations of several simplices.
This section and the next follow the plan of Garber \cite[\S\S7--9]{Gar}.
The corresponding statements of \cite{Gar} are indicated at each step.

An \emph{integral affine map} is a map $v\mapsto gv+t$ with $t\in\Z^6$ and $g$
an integral matrix of determinant $\pm1$. Such a map preserves $\Z^6$. For a
matrix $g$ we write $Q\circ g$ for the form with $(Q\circ g)[v]=Q[gv]$. An
integral affine map takes $\Del(Q)$ to the Delone subdivision of the form
$Q\circ g^{-1}$, which has the same $\lambda$ and $\mu$ as $Q$. An integral
affine change of coordinates is the application of such a map.

Let $S$ and $S'$ be unimodular simplices on opposite sides of a common facet.
After an integral affine change of coordinates, $S=\{0,e_1,\ldots,e_6\}$ and
$S'=\{x,e_1,\ldots,e_6\}$. We call $x$ the \emph{apex} of $S'$. The matrix with
the rows $e_i-x$ has determinant $1-\sum_ix_i$, so unimodularity of $S'$ gives
$\sum_ix_i\in\{0,2\}$. The facet lies in the hyperplane $\sum_iy_i=1$, and $x$
and $0$ lie on opposite sides of it, so $\sum_ix_i=2$. As in
\cite[Definition~3.1]{Gar}, the coordinates of $x$ in non-increasing order are
the \emph{type} of the facet. Since $0=-x+\sum_ix_ie_i$, the type does not
depend on which of the two simplices is taken as $S$. Three types will remain:
\[
 A=(1,1,1,0,0,-1),\quad B=(1,1,0,0,0,0),\quad C=(1,1,1,1,-1,-1).
\]

Let $\mu(Q)=1$ and $\lambda(Q)>2$. An edge $e$ of a Delone simplex joins two
points of a sphere of radius at most one, so $Q[e]\le4$.
The edge vectors of the Delone subdivision define the facets
of the Voronoi cell and are called \emph{Voronoi relevant vectors}.
By a theorem of Voronoi
\cite[Chapter~21, Theorem~10]{CS}
\[
 Q[e]<Q[w]\qquad\text{whenever } w\equiv e \bmod 2 \text{ and } w\ne\pm e .
\]
In particular no edge lies in $2\Z^6$, and two edges in the same class modulo
$2$ agree up to sign. We call these the parity conditions.

All exclusions below come from linear inequalities. Suppose that some given
simplices belong to $\Del(Q)$, and write $\lambda=\lambda(Q)$. Then
\begin{equation}\label{eq:ineq}
\begin{gathered}
 \lambda\le Q[w]\ \ (w\in\Z^6\setminus\{0\}),\qquad Q[e]\le4,\qquad
 Q[e]\le Q[w]\ \ (w\equiv e\bmod 2),\\
 M_Q(a)\le1,\qquad h(w)\le Q[w]\ \ (w\in\Z^6).
\end{gathered}
\end{equation}
Here $e$ is an edge of one of the given simplices, $a$ is a vector of affine
weights on one of them as in \eqref{eq:moment}, and $h$ is the affine function
that agrees with $Q$ at the vertices of one of them. The first inequality is the
definition of $\lambda$, the second and third were shown above, the fourth is
\eqref{eq:moment}, and the last is the empty-sphere condition: if the simplex
has circumcentre $c$ and squared circumradius $r^2$, then
$h(w)=Q[w]-Q[w-c]+r^2$, so $h(w)\le Q[w]$ says that $w$ does not lie inside the
circumsphere. Moreover $h(w)=\sum_i\beta_i(w)Q[v_i]$, where the
$v_i$ are the vertices of the simplex and the $\beta_i(w)$ are the barycentric
coordinates of $w$ with respect to them, which do not depend on $Q$. Each is
linear in
the entries of $Q$ and in $\lambda$, so a nonnegative rational combination that
reads $\lambda\le b$ is an exact upper bound for $\lambda(Q)$.

\begin{lemma}[cf.\ {\cite[Lemmas~7.2, 7.3 and~7.6]{Gar}}]\label{lem:types}
If $\mu(Q)=1$ and $\lambda(Q)>2$, every facet of $\Del(Q)$ has type $A$, $B$ or
$C$.
\end{lemma}
\begin{proof}
By Lemma~\ref{lem:simp} all Delone cells are unimodular simplices, so every
facet has a type. Let $S=\{0,e_1,\ldots,e_6\}$ and $S'=\{x,e_1,\ldots,e_6\}$ be
Delone simplices as above.

The next two estimates are those of \cite[Lemmas~5.6 and~5.7]{Gar}. His
constants depend on his bound for $\det Q$, so we repeat the computation with
$\det Q>3$. Let $M$ be the inertia matrix of $S$ in Euclidean coordinates, as in
the
proof of Lemma~\ref{lem:simp}. Write $w_i$ for the Euclidean images of
its vertices, $\bar w$ for their centroid, and $\ell$ for the smallest
eigenvalue of $M$. Since $V=1$ we have $\det M=\det Q/7>3/7$, and the other five
eigenvalues have sum at most $7-\ell$, so $3/7<\ell((7-\ell)/5)^5$. The
smallest eigenvalue satisfies $\ell\le\operatorname{tr}M/6\le7/6$. The right
side increases for $\ell\le7/6$ and is less than $3/7$ at $\ell=1/12$; hence
$\ell>1/12$. If $\sum_ib_i=0$, then
$\|\sum_ib_iw_i\|^2=\|\sum_ib_i(w_i-\bar w)\|^2\ge\ell\|b\|^2$.
The last inequality holds because the Gram matrix of the vectors $w_i-\bar w$
has the same nonzero eigenvalues as $M$, and its kernel is spanned by the
all-ones vector.

We apply this to an edge $x-e_i$ of $S'$. Number the vertices of $S$ as $v_0=0$
and $v_j=e_j$ for $1\le j\le6$. Then
\[
 x-e_i=\sum_{j=0}^6b_jv_j\qquad\text{with}\qquad
 b_0=-1,\quad(b_1,\ldots,b_6)=x-e_i .
\]
The coefficients $b_j$ sum to zero, because the coordinates of $x$ sum to $2$.
Their squares sum to
\[
 \|b\|^2=1+\|x-e_i\|^2=\textstyle\sum_jx_j^2-2x_i+2 .
\]
Since $x-e_i$ is an edge of a Delone simplex, $Q[x-e_i]\le4$. On the other hand
$Q[x-e_i]=\|\sum_jb_jw_j\|^2\ge\ell\|b\|^2>\|b\|^2/12$. Hence $\|b\|^2<48$
for every $i$. The index $i$ with the smallest $x_i$ gives the strongest
condition,
\[
 \textstyle\sum_j x_j^2-2\min_j x_j+2<48 .
\]

Since the coordinates of $x$ sum to $2$, we have $\min_jx_j\le0$, and the bound
implies $|x_j|\le6$ for all $j$; the program searches the larger box
$[-8,8]^6$, which contains all solutions, and applies the bound
there. A permutation of the coordinates fixes $S$, so it suffices to consider vectors
$x$ with sorted coordinates. Of these, $51$ satisfy the bound and the parity
conditions for the edges of $S$ and $S'$. For $x$ the parity conditions say
that no edge $x-e_i$ of $S'$ lies in $2\Z^6$, and that an edge $x-e_i$ which is
congruent modulo $2$ to an edge $e_j$ or $e_j-e_k$ of $S$ is equal to it up to
sign. For $48$ of them,
\texttt{pc6\_facet\_sqrt2.py} verifies an identity $\lambda(Q)\le b$ with
$b\le49/25<2$, obtained as a nonnegative rational combination of inequalities
\eqref{eq:ineq} for $S$ and $S'$. Of the inequalities \eqref{eq:ineq}, only
finitely many are used. In $\lambda\le Q[w]$ the vector $w$ is a nonzero vector
of $\{-1,0,1\}^6$ or an edge of $S$ or $S'$. In $Q[e]\le Q[w]$ it is a vector of
$\{-1,0,1\}^6$. In $h(w)\le Q[w]$ it is a point of $\{-1,0,1\}^6\cup S\cup S'$.
The only moments used are those with equal weights.
For example, for $x=(1,1,1,1,1,-3)$ the identity
\[
 \sum_{i=1}^5Q[e_i-e_6]=Q[e_6]+Q[x-e_6]+h(x)-Q[x],\qquad
 h(x)=\sum_jx_jQ[e_j],
\]
holds for every $Q$; here $h$ is the affine function of the
empty-sphere condition for $S$. The vectors $e_i-e_6$ are nonzero, $e_6$ and
$x-e_6$ are edges of $S$ and $S'$, and $h(x)\le Q[x]$. Hence $5\lambda\le4+4$,
that is, $\lambda\le8/5$.
Only $A$, $B$ and $C$
remain. In \cite{Gar} the same three types remain, but two further types
survive the corresponding step and require a search over larger configurations.
\end{proof}

\section{Recognition of the Delone cells}\label{sec:recognition}

For a competitor with $\gamma(Q)\le\gstar$, the normalization
in Section~\ref{sec:simplices} gives $\mu(Q)=1$ and $\lambda(Q)>452/225$ by
\eqref{eq:cut}. In this section we use $\mu(Q)=1$ and the rational lower bound
$\lambda(Q)\ge452/225$ as hypotheses for the local exclusions.
By Lemmas~\ref{lem:simp} and~\ref{lem:types}, $\Del(Q)$ is then a unimodular
triangulation whose facets have types $A$, $B$ and $C$.

Lemma~\ref{lem:table} certifies which neighbours can occur
in the local configurations below. These exclusions ensure that a facet of
type $A$ occurs. The two simplices sharing it force a triangulation of a
nine-vertex cell. This triangulation then forces one of three triangulations
of the cell across a chosen boundary facet (Lemma~\ref{lem:local}).
Lemma~\ref{lem:model} identifies the two model cells as Delone cells of
$E_6^*$. The symmetries of these cells carry the local argument to every
facet. Since every cell of $\Del(E_6^*)$ can be reached from the first by
crossing facets, each is filled by simplices of $\Del(Q)$
(Lemma~\ref{lem:recognition}).

\smallskip\noindent\emph{The model cells.}
Let $S=\{0,e_1,\ldots,e_6\}$ and
\begin{gather*}
 x=(1,1,1,-1,0,0),\qquad z=(1,1,1,0,-1,-1),\\
 a=(-1,-1,-1,1,1,1),\qquad b=(-1,0,0,0,1,1),\qquad c=(-1,0,0,1,0,0),\\
 T_1=\{e_1,e_2,e_3\},\quad T_2=\{0,e_4,x\},\quad T_3=\{e_5,e_6,z\},\\
 T_4=\{a,e_2,e_3\},\quad T_5=\{0,e_4,b\},\quad T_6=\{e_5,e_6,c\}.
\end{gather*}
The triangles $T_1,T_2,T_3$ have a common centroid, and so do $T_4,T_5,T_6$. Let
$P$ be the convex hull of the nine vertices of $T_1,T_2,T_3$, the \emph{model
cell}, and $P'$ that of $T_4,T_5,T_6$. The triangulation of $P$ with \emph{whole
triangle} $T_k$ consists of the nine simplices formed by $T_k$ and one edge from
each of the other two triangles; similarly for $P'$. Two of these simplices are
\emph{adjacent} if they differ in one vertex. The planes of the three triangles pass through the common centroid, and their
directions together span $\R^6$. For a convex hull of polytopes in this position
the facets are the convex hulls of one facet from each of them. So each facet of
$P$ is the convex hull of one edge from each triangle. It is a simplex with six
vertices, and $P$ has $27$ facets; compare \cite[Proposition~11.4]{SV}. The cells $P$ and
$P'$ share the facet $F_0$ of $S$ opposite $e_1$, with the vertices
$0,e_2,\ldots,e_6$.

The nine vertices of $P$ span $\R^6$, so their affine dependencies form a space
of dimension $9-7=2$. The two relations saying that the three triangles have the
same centroid are independent, so they span it. Hence every permutation of the vertices
that maps triangles to triangles extends to an affine map, which is integral
because the vertex differences generate $\Z^6$. The same holds for $P'$, and for
every bijection from the vertices of $P$ to those of $P'$ that maps triangles to
triangles.

We write $S'=\{x,e_1,\ldots,e_6\}$, and $S_B$ and $S_C$ for the simplices
$\{y,e_1,\ldots,e_6\}$ with $y=(1,1,0,0,0,0)$ and $y=(1,1,1,1,-1,-1)$. Further
$S''$ is $S$ with $e_4$ replaced by $x$, and $S_a,S_b,S_c$ are $S$ with $e_1$
replaced by $a$, $b$, $c$. Let $\mathcal T$ be the triangulation of $P$ with
whole triangle $T_1$.

\smallskip\noindent\emph{Exclusions.} As in
\cite[Definition~7.4 and Lemma~7.6]{Gar}, but with linear bounds for
$\lambda(Q)$ in place of his bounds for $\det Q$, a \emph{configuration} is a
finite set of unimodular simplices assumed to lie in $\Del(Q)$. Simplices are
taken up to translation and central inversion, which preserve $\Del(Q)$. A
configuration is \emph{excluded} in one of two ways.
\begin{enumerate}
\item[(E1)] An identity $\lambda\le b<452/225$, obtained from \eqref{eq:ineq}
for its simplices, contradicts the hypothesis on $\lambda(Q)$.
\item[(E2)] Choose a facet $v_1,\ldots,v_6$ of one of its simplices, opposite
the vertex $u$. The integral affine map that takes $0$ to $u$ and $e_i$ to
$v_i$ takes a point $y$ with $\sum_iy_i=2$ to $-u+\sum_iy_iv_i$. So by
Lemma~\ref{lem:types} the neighbour across the facet has apex
$-u+\sum_iy_iv_i$, with $y$ one of the $60+15+15=90$ permutations of $A$, $B$
and $C$.
Candidates whose edges violate the parity conditions are discarded. The
configuration is excluded if every remaining candidate, added to it, gives an
excluded configuration; in particular if no candidate remains.
\end{enumerate}
If a configuration is excluded, then so is every configuration that contains its
image under an integral affine map, because the inequalities \eqref{eq:ineq},
the parity conditions and the types are invariant under such maps.

\begin{lemma}\label{lem:table}
If the simplices in the second column of a row of Table~\ref{tab:gluing} belong
to $\Del(Q)$, then the neighbour across the stated facet has one of the
remaining apices. Moreover, if no facet of $\Del(Q)$ has type $A$, then neither
$\{S,S_B\}$ nor $\{S,S_C\}$ is contained in $\Del(Q)$.
\end{lemma}
\begin{proof}
The program \texttt{pc6\_gluing\_compact.py} excludes every other candidate by
(E1) and (E2), with $59$ identities and nine steps (E2) for the six rows. For
the last statement only the $30$ permutations of $B$ and $C$ are candidates in
(E2); the program excludes both configurations with $33$ identities and $18$
steps (E2), four of them with no remaining candidate. Three identities are
used for both parts, so there are $89$ identities in all. Exclusions obtained
with the restricted candidates are used only there.
The largest of the $89$ bounds in (E1) is $2.0088517\ldots$, for
a configuration of two simplices. It lies only about $4\cdot10^{-5}$ below
$452/225$, so the certificates use almost all of the room given by
\eqref{eq:cut}: they exclude the same configurations for every $Q$ with
$\gamma(Q)<1.411094$, a ratio only about $1.3\cdot10^{-5}$ above $\gstar$.
\end{proof}

\begin{table}[ht]
\centering\small\setlength{\tabcolsep}{4pt}
\begin{tabular}{@{}clcccll@{}}
\hline
row & assumed in $\Del(Q)$ & facet & parity & (E1), (E2) & remaining apex (type) & \cite{Gar}\\
\hline
1 & $S$, $S'$ & $S$, $e_4$ & 51 & 38 & $x$ ($A$) & Claim~8.1\\
2 & $S$, $S'$, $S''$ & $S$, $e_5$ & 32 & 57 & $z$ ($A$) & Claim~8.2\\
3 & $\mathcal T$ & $S$, $e_1$ & 71 & 16 & $a$ ($C$), $b$ ($B$), $c$ ($B$) & Claim~9.1\\
4 & $\mathcal T$, $S_a$ & $S_a$, $e_6$ & 79 & 10 & $c$ ($A$) & Claim~9.1\\
5 & $\mathcal T$, $S_b$ & $S_b$, $e_6$ & 79 & 10 & $c$ ($A$) & Claim~9.1\\
6 & $\mathcal T$, $S_c$ & $S_c$, $e_4$ & 79 & 10 & $b$ ($A$) & Claim~9.1, by symmetry\\
\hline
\end{tabular}
\caption{The exclusions of Lemma~\ref{lem:table}. A facet is given by a simplex
and the vertex opposite to it. Of the $90$ candidate neighbours across the
facet, the stated numbers are discarded by parity or excluded by (E1) or (E2),
and the others remain; the type is that of the facet with the remaining
neighbour. The last column gives the statement of \cite{Gar} with the same
content.}\label{tab:gluing}
\end{table}

\begin{lemma}[cf.\ {\cite[Claim~8.5, Corollary~8.3 and Claim~9.1]{Gar}}]\label{lem:local}
The following hold.
\begin{enumerate}
\item[(i)] Some facet of $\Del(Q)$ has type $A$.
\item[(ii)] Two simplices of $\Del(Q)$ that share a facet of
type $A$ are, after an integral affine change of coordinates, $S$ and $S'$. If $\Del(Q)$ contains
$S$ and $S'$, then it contains $\mathcal T$.
\item[(iii)] If $\Del(Q)$ contains $\mathcal T$, then it contains
one of the three triangulations of $P'$.
\end{enumerate}
\end{lemma}
\begin{proof}
(i) Suppose not. Take any simplex of $\Del(Q)$. It is unimodular,
so after an integral affine change of coordinates it is $S$. By Lemma~\ref{lem:types} its
neighbour across the facet opposite $0$ is $\{y,e_1,\ldots,e_6\}$ with $y$ a
permutation of $B$ or $C$. A permutation of the coordinates fixes $S$, so we may
assume that this neighbour is $S_B$ or $S_C$. This contradicts the last
statement of Lemma~\ref{lem:table}.

\smallskip
(ii) The first statement holds by the definition of the type:
the two simplices are $S$ and $\{x',e_1,\ldots,e_6\}$ with $x'$ a permutation of $A$, and a
permutation of the coordinates takes $x'$ to $x$.

A simplex of $\mathcal T$ consists of $T_1$, an edge of $T_2$ and an edge of
$T_3$. So the nine simplices form a $3\times3$ grid, and two of them are
adjacent if they differ in exactly one of the two edges. The simplex $S$ has the
edges $\{0,e_4\}$ and $\{e_5,e_6\}$, and the four simplices adjacent to it arise
from $S$ by replacing $0$ by $x$, or $e_4$ by $x$, or $e_5$ by $z$, or $e_6$ by
$z$. The first of them is $S'$. By row~1 the second, $S''$, belongs to
$\Del(Q)$, and then by row~2 so does the third. The exchange of the coordinates
$5$ and $6$ fixes $S$, $S'$ and $S''$ and maps the third simplex to the fourth.
So row~2, applied to the form obtained from $Q$ by this exchange, gives the
fourth.

The vertex permutations of $P$ that map $T_1$ to itself and triangles to
triangles map $\mathcal T$ to itself. They act transitively on the $36$ ordered
pairs of adjacent simplices: they permute the vertices of $T_2$ and those of
$T_3$ independently, and they can exchange $T_2$ and $T_3$. Let $\sigma,\sigma'$
be adjacent simplices of $\mathcal T$ that lie in $\Del(Q)$, and let $\pi$ be
such a permutation with $\pi(S)=\sigma$ and $\pi(S')=\sigma'$. Then
$\pi^{-1}\Del(Q)$ is the Delone triangulation of a form with the same $\mu$ and
$\lambda$, and it contains $S$ and $S'$. By the preceding paragraph it contains
the four simplices adjacent to $S$, so $\Del(Q)$ contains the four simplices
adjacent to $\sigma$. Starting from $S$ and $S'$, two such steps reach all nine
simplices. This is the argument of \cite[Corollary~8.3]{Gar}, with rows 1 and 2
in place of his Claims~8.1 and~8.2.

\smallskip
(iii) By row~3 the neighbour of $S$ across $F_0$ is $S_a$, $S_b$
or $S_c$. Now
\[
 S_a=T_4\cup\{0,e_4\}\cup\{e_5,e_6\},\qquad
 S_b=T_5\cup\{e_2,e_3\}\cup\{e_5,e_6\},\qquad
 S_c=T_6\cup\{e_2,e_3\}\cup\{0,e_4\},
\]
so each of them consists of one triangle of $P'$ and one edge from each of the
other two. By rows 4--6, $\Del(Q)$ then also contains $S_a$ with $e_6$ replaced
by $c$, or $S_b$ with $e_6$ replaced by $c$, or $S_c$ with $e_4$ replaced by
$b$, respectively. This second simplex contains the same triangle and differs
from the first in one vertex. So $\Del(Q)$ contains two adjacent simplices of
the triangulation of $P'$ with whole triangle $T_4$, $T_5$ or $T_6$. Choose a
bijection from the vertices of $P$ to those of $P'$ that maps $T_1$ to this
whole triangle, triangles to triangles, and $(S,S')$ to this pair. It extends to
an integral affine map $\varphi$. Then $\varphi^{-1}\Del(Q)$ is the Delone
triangulation of a form with the same $\mu$ and $\lambda$, and it contains $S$
and $S'$. By (ii) it contains $\mathcal T$, so $\Del(Q)$ contains
$\varphi(\mathcal T)$, which is the triangulation of $P'$ with whole triangle
$T_4$, $T_5$ or $T_6$. This is the argument of \cite[Claim~9.1]{Gar}, with rows
3--6 in place of his computations.
\end{proof}

Statement (i) is weaker than \cite[Claim~8.5]{Gar}, where every simplex is
shown to have a facet of type $A$. It suffices for Lemma~\ref{lem:recognition}.

\begin{lemma}\label{lem:model}
Let
\[
 D'=\begin{pmatrix}
 4&1&1&3&2&2\\ 1&4&1&3&2&2\\ 1&1&4&3&2&2\\ 3&3&3&6&3&3\\ 2&2&2&3&4&1\\
 2&2&2&3&1&4
 \end{pmatrix}.
\]
Then the following hold.
\begin{enumerate}
\item[(i)] $D'=U^\mathsf TDU$ for an integral matrix $U$ of determinant $\pm1$,
where $D$ is the Gram matrix of $E_6^*$ in \cite[\S11.4]{SV}, displayed in
\eqref{eq:D} below. In particular $D'$ is positive definite, and $\Del(D')$ is
$\Del(E_6^*)$ in the present coordinates.
\item[(ii)] In $P$ and in $P'$, two distinct vertices $v,w$ satisfy $D'[v-w]=6$
if they lie in the same triangle and $D'[v-w]=4$ otherwise.
Hence every vertex has squared $D'$-distance $2$ from the common
centroid of the three triangles, since an equilateral triangle with squared side
$6$ has squared circumradius $2$.
\item[(iii)] $P$ and $P'$ are Delone cells of $D'$, lying on opposite sides of
their common facet.
\item[(iv)] Every full-dimensional cell of $\Del(D')$ is a
\emph{copy} of $P$, that is, the image of $P$ under an integral affine isometry
of $D'$.
\end{enumerate}
\end{lemma}
\begin{proof}
The cells of $\Del(E_6^*)$ are described in \cite[Proposition~11.4]{SV}. We need
them in the coordinates of the model cells, so statements
(i)--(iii) are checked directly, in exact arithmetic, by the function \texttt{check\_model} of
\texttt{pc6\_gluing\_compact.py}. For (iii) the check is a finite enumeration. Let $m$ be the
common centroid of the triangles of $P$, so that $3m=(1,1,1,0,0,0)$ is integral.
The nine vertices $v$ of $P$ satisfy $D'[3v-3m]=18$; that is, they have squared
distance $2$ from $m$. All diagonal entries of $D'^{-1}$ are $2/3$. So if a
lattice point $v$ has squared distance at most $2$ from $m$, the
Cauchy--Schwarz inequality gives
$(3v_i-3m_i)^2\le18\,(D'^{-1})_{ii}=12$ for every $i$. The program runs through
the $216$ lattice points of this box and finds $D'[3v-3m]\ge18$,
with equality
exactly at the nine vertices. The same is done for $P'$, where the box has $144$
points. So $P$ and $P'$ are Delone cells of $D'$. They share the six vertices of
$F_0$ and lie on opposite sides of it.

\smallskip\noindent(iv) The vertex permutations of $P$ that map
triangles to triangles extend to integral affine maps, as shown before the lemma,
and by (ii) they preserve the distances between the vertices. Since seven of the
vertices are affinely independent, these maps are isometries of $D'$, so they
preserve $\Del(D')$. They act transitively on the $27$ facets of $P$, because
they permute the vertices within each triangle arbitrarily. In the same way, a
bijection from the vertices of $P$ to those of $P'$ that maps triangles to
triangles extends to an integral affine isometry of $D'$. So by (iii) the cell
across $F_0$ is a copy of $P$, and by transitivity so is the cell across every
facet of $P$. Applying an isometry, the cell across every facet of a copy is a
copy. Any two cells of $\Del(D')$ are joined by a chain of cells in which
consecutive ones share a facet, and $P$ itself is a copy. Hence every cell is a
copy.
\end{proof}

\begin{lemma}[cf.\ {\cite[\S9]{Gar}}]\label{lem:recognition}
Let $\mu(Q)=1$ and $\lambda(Q)\ge452/225$. Then, after an integral affine change
of coordinates, every simplex of $\Del(Q)$ lies in a cell of $\Del(D')$, that
is, of $\Del(E_6^*)$.
\end{lemma}
\begin{proof}
By Lemma~\ref{lem:local}(i) and (ii), after
an integral affine change of coordinates $\Del(Q)$ contains the triangulation
$\mathcal T$ of $P$. By Lemma~\ref{lem:model}(iv) every cell of
$\Del(D')$ is a copy of $P$. An integral affine isometry of $D'$ takes triangles
to triangles by
Lemma~\ref{lem:model}(ii), so a copy has three triangulations, the images of
those of $P$. Each facet of $P$ is the convex hull of one edge from each
triangle. It is a simplex, and it is a face of a simplex in each of the
three triangulations of $P$. Hence the triangulations chosen in two copies with
a common facet always agree on that facet. Call a copy \emph{filled} if
$\Del(Q)$ contains one of its three triangulations. We show that every cell
sharing a facet with a filled copy is again a filled copy.

Consider first $P$ itself. By the proof of
Lemma~\ref{lem:model}(iv), the vertex permutations of $P$ that map triangles to
triangles are isometries of $D'$. They act
transitively on the $81$ pairs consisting of a whole triangle $T_k$ and a facet
$F$ of $P$: the triangles can be permuted arbitrarily, and so can the vertices
within each triangle. Let $\pi$ be one that takes $(T_1,F_0)$ to $(T_k,F)$. If
$\Del(Q)$ contains the triangulation of $P$ with whole triangle $T_k$, then
$\pi^{-1}\Del(Q)$ contains $\mathcal T$. It is the Delone triangulation of a
form satisfying our hypotheses, so by Lemma~\ref{lem:local}(iii)
it contains a triangulation of $P'$, and $\Del(Q)$ contains one of $\pi(P')$. By
Lemma~\ref{lem:model}(iii), $P'$ is the cell of $\Del(D')$ across $F_0$, so
$\pi(P')$ is the cell across $F$. Thus, if $P$ is filled, then the cell across
each of its $27$ facets is a filled copy.

A filled copy is $\theta(P)$ for an integral affine isometry $\theta$ of $D'$.
Then $\theta^{-1}\Del(Q)$ is the Delone triangulation of a form satisfying our
hypotheses, and it contains a triangulation of $P$. By the last statement, the
cells across the facets of $P$ are filled copies with respect to
$\theta^{-1}\Del(Q)$. Applying $\theta$, the cells across the facets of
$\theta(P)$ are filled copies with respect to $\Del(Q)$. Any two cells of
$\Del(D')$ are joined by a chain of cells in which consecutive ones share a
facet. Hence all cells of $\Del(D')$ are filled copies.

A simplex of $\Del(Q)$ has an interior point in some cell of $\Del(D')$. This
cell is filled by simplices of $\Del(Q)$, and a point in the interior of one
simplex of a triangulation lies in no other simplex. So the simplex is one of
those filling the cell. The argument is that of
\cite[\S9]{Gar}. There the cells are recognized as those of $E_6^*$ through the
optimal covering form, which satisfies his hypotheses. That form is of no use
for $\gamma$, so we use Lemma~\ref{lem:model} instead.
\end{proof}

\section{Selecting the refinement by triangle centroids}\label{sec:words}

We now restrict the possible triangulations that refine the Delone
subdivision of $E_6^*$. Inequalities at the centroids of triangles in
its Delone cells leave a single orbit under its isometry group.

The basis of $D'$ makes the model cells $P$ and $P'$ explicit
in terms of the standard simplex. For the refinement search and the equality
case we use the basis of \cite[\S11.4]{SV}, in which the refinement certificate
and the family $D+xR_1$ of Section~\ref{sec:simplex} are expressed.
By Lemma~\ref{lem:model}(i), the unimodular map $v\mapsto Uv$ sends
$\Del(D')$ to $\Del(D)$ and $\Del(Q)$ to $\Del(Q\circ U^{-1})$.
It therefore preserves the refinement relation and the packing-covering
ratio.

In this basis the Gram matrix of $E_6^*$ is
\begin{equation}\label{eq:D}
 D=\begin{pmatrix}
 4&1&2&2&-1&1\\ 1&4&2&2&2&1\\ 2&2&4&1&1&2\\
 2&2&1&4&1&2\\ -1&2&1&1&4&2\\ 1&1&2&2&2&4
 \end{pmatrix},
\end{equation}
for which $\lambda(D)=4$, $\mu(D)=2$ and $\gamma(D)=\sqrt2$. An \emph{isometry}
of $D$ is an integral matrix $g$ with $g^\mathsf TDg=D$.

\begin{lemma}\label{lem:refdata}
The following hold.
\begin{enumerate}
\item[(i)] Every full-dimensional cell of $\Del(D)$ is an
integral affine isometric copy of $U(P)$, where $U$ is the change of basis in
Lemma~\ref{lem:model}(i). There are $40$ such cells up to translation and
central inversion. So, by Lemma~\ref{lem:model}(ii), the nine vertices
of a cell form three triangles with a common centroid $c$, the centre of the
cell, and $D[x-c]=2$ for every vertex $x$.
\item[(ii)] $D$ has $27$ pairs $\pm v$ of shortest vectors and $36$ pairs $\pm
r$ with $D[r]=6$. The reflections in the vectors $r$ are isometries of $D$, and
the group they generate is transitive on the $27$ pairs.
\item[(iii)] For a shortest vector $u$ and a cell with centre $c$, exactly one
of the three triangles $T$ satisfies $u^\mathsf TD(x-c)=0$ for all $x\in T$.
Taking it as whole triangle in every cell defines a triangulation $\mathcal R_u$
refining $\Del(D)$. The $27$ triangulations $\mathcal R_u$ are distinct, and
$g\mathcal R_u=\mathcal R_{gu}$ for every isometry $g$ of $D$.
\end{enumerate}
\end{lemma}
\begin{proof}
(i) By Lemma~\ref{lem:model}(iv), every full-dimensional cell of
$\Del(D')$ is an integral affine isometric copy of $P$. Lemma~\ref{lem:model}(i) carries these
copies to those of $U(P)$ in $\Del(D)$, preserving the distances in
Lemma~\ref{lem:model}(ii). A triangulation of $P$ consists of nine simplices,
each equivalent to the standard simplex under an integral affine symmetry of
$P$. Thus each cell has normalized volume $9$, and a fundamental domain has
normalized volume $6!$, giving $6!/9=80$ translation classes. The centre
$(e_1+e_2+e_3)/3$ of $P$ has order three modulo $\Z^6$, as does the centre $c$
of each copy. Hence $c$ and $-c$ are distinct modulo $\Z^6$, and central
inversion pairs the $80$ classes.

\smallskip\noindent(ii) The shortest vectors and reflections
are described in \cite[Proposition~11.4]{SV}. The program
\texttt{verify\_refinements.py} checks their counts and the action of the
reflections in integer arithmetic. It uses \texttt{refinement\_model.py} to
enumerate the cells and their triangles in the coordinates needed for the
certificates in Lemma~\ref{lem:words}.

\smallskip\noindent(iii) For each shortest-vector pair the
program checks that exactly one triangle in each cell satisfies the
orthogonality condition and that the $27$ lists of triangle choices are
distinct. The choices made in the individual cells fit together to a
triangulation of $\R^6$. Indeed, as for the model cell in
Section~\ref{sec:recognition}, every facet of a cell is the convex hull of one
edge from each of its three triangles. It is a simplex and a face of a simplex
in each of the three triangulations of the cell, so the triangulations chosen in
neighbouring cells agree on their common facet. The relation $g\mathcal
R_u=\mathcal R_{gu}$ holds by the definition of $\mathcal R_u$. So by (ii) the
$27$ triangulations form one orbit under the isometries of $D$.
\end{proof}

\begin{lemma}\label{lem:words}
Let $Q$ be a positive definite form with $\gamma(Q)<\sqrt2$ whose Delone
triangulation refines $\Del(D)$. Then $\Del(Q)=\mathcal R_u$ for a shortest
vector $u$ of $D$.
\end{lemma}
\begin{proof}
The proof is the analogue for $\gamma$ of the search over partial triangulations
in \cite[proof of Theorem~11.6]{SV}, with linear certificates in place of
determinant bounds. That theorem concerns the covering density, so it cannot be
used for $\gamma$.

\smallskip\noindent(i) \emph{Words.}
A cell of $\Del(D)$ contains no lattice points other than its vertices, so
$\Del(Q)$ restricts on it to one of its three
triangulations \cite[Proposition~11.4]{SV}. Since $\Del(Q)$ is invariant under
translations and central inversion, it is described by a word: one whole
triangle for each of the $40$ cells.

\smallskip\noindent(ii) \emph{Linear conditions.}
Scale $Q$ to $\lambda(Q)=4$, put $H=Q-D$ and $\langle H,M\rangle=\operatorname{tr}(HM)$.
For each of the $27$
shortest vectors $v$ of $D$ we have $\langle H,vv^\mathsf T\rangle=Q[v]-4\ge0$.
Let $T$ be the whole triangle of $\Del(Q)$ in a cell with centre $c$. It is a
face of a Delone simplex, so \eqref{eq:moment} with equal weights on $T$ gives
\begin{equation}\label{eq:linear}
 \frac13\sum_{x\in T} Q[x-c]\le\mu(Q)<2
   =\frac13\sum_{x\in T}D[x-c];
\end{equation}
the strict inequality is $\gamma(Q)<\sqrt2$, and the equality
holds by Lemma~\ref{lem:refdata}(i). With the integral matrix
$B_T=\sum_{x\in T}(3x-3c)(3x-3c)^\mathsf T$ this reads $\langle H,B_T\rangle<0$.

\smallskip\noindent(iii) \emph{Normalization.}
For an isometry $g$ of $D$, the form $Q\circ g$ again satisfies the hypotheses
of the lemma: it has the same
$\lambda$ and $\mu$, and $\Del(Q\circ g)=g^{-1}\Del(Q)$ refines $\Del(D)$. Its
values on the shortest vectors of $D$ are those of $Q$ in a different order,
since $(Q\circ g)[v]=Q[gv]$. So we may replace $Q$ by $Q\circ g$, and we use
this to arrange some of these values by size.

Let $\Gamma_1$ be the group generated by the reflections of
Lemma~\ref{lem:refdata}(ii), and fix a shortest vector $v_1$. The orbit of the
pair $\pm v_1$ under $\Gamma_1$ consists of all $27$ pairs. Replacing $Q$ by
$Q\circ g$ for a suitable $g\in\Gamma_1$, we may assume that $Q[v_1]\ge Q[w]$
for all $w$ in this orbit. These are $26$ comparisons. Next let $\Gamma_2$ be
the subgroup generated by the reflections that fix the pair $\pm v_1$, and fix a
second shortest vector $v_2$. The orbit of $\pm v_2$ under $\Gamma_2$ has $16$
pairs, and replacing $Q$ by $Q\circ g$ for a suitable $g\in\Gamma_2$ we may
assume that $Q[v_2]\ge Q[w]$ on this orbit. The first $26$ comparisons remain
valid, because $g$ fixes $\pm v_1$ and permutes its orbit.
The verifier computes successive orbits of $27,16,10,6,2$ pairs.
The five steps therefore give $26+15+9+5+1=56$ comparisons
$Q[v]\ge Q[w]$, that is, $\langle H,vv^\mathsf T-ww^\mathsf T\rangle\ge0$. Let $\mathcal M$ be the set of these $56$ matrices together with
the $27$ matrices $vv^\mathsf T$. The selected vectors are
$v_1=e_6$, $v_2=e_2$, $v_3=e_2-e_4-e_5+e_6$, $v_4=e_2-e_3-e_5+e_6$ and
$v_5=e_1$.

\smallskip\noindent(iv) \emph{Exclusion.} Suppose that
\begin{equation}\label{eq:farkas}
 \sum_T b_T B_T=\sum_{M\in\mathcal M}d_M M,\qquad
 b_T,d_M\in\Z_{\ge0},\quad\sum_T b_T>0 ,
\end{equation}
where $T$ runs over some triangles. Pairing with $H$ shows that these cannot all
be whole triangles of $\Del(Q)$: the left side would be negative and the right
side nonnegative.

For example, the last identity in the certificate file excludes,
after normalization, that two triangles $T'$ and $T''$ are both whole (triangle
$2$ in cells $5$ and $11$, counting from zero as in the verifier). For each
triangle the three vectors $3(x-c)$ are
\[
 \begin{array}{l@{\qquad}lll}
 T'    & (0,-2,1,0,1,1)     & (0,1,-2,0,-2,1)   & (0,1,1,0,1,-2)\\
 T''   & (-2,0,1,3,-1,-1)   & (1,-3,1,0,2,-1)   & (1,3,-2,-3,-1,2).
 \end{array}
\]
Let $V$ consist of the following nine shortest vectors of $D$,
\[
 \begin{array}{lll}
 (0,0,0,1,0,-1)   & (0,1,0,0,-1,0)    & (0,1,0,-1,0,0)\\
 (0,1,-1,0,0,0)   & (0,1,-1,-1,-1,1)  & (1,0,0,-1,1,0)\\
 (1,0,-1,-1,0,1)  & (1,-1,0,0,1,0)    & (1,1,-1,-1,0,0).
 \end{array}
\]
Pairing the certificate with $H=Q-D$ gives
\[
 \begin{aligned}
 \langle H,B_{T'}+B_{T''}\rangle
  ={}&3\sum_{v\in V}\bigl(Q[v]-4\bigr)
       +3\bigl(Q[e_2]-Q[e_1-e_3+e_5]\bigr)\\
     &+3\bigl(Q[e_2-e_3-e_5+e_6]-Q[e_1]\bigr).
 \end{aligned}
\]
If both triangles are whole, the left side is strictly negative by (ii).
Each $Q[v]-4$ is nonnegative since $\lambda(Q)=4$. The other two differences
are nonnegative by the second and fourth normalization steps in (iii),
since $e_1-e_3+e_5$ lies in the orbit of step two and $e_1$ in that of step
four. This contradiction excludes every branch containing
the two choices.

The program branches on the three choices in one cell at a
time. After normalization, \texttt{verify\_refinements.py}
checks all $113$ splits and all $226$ exclusion certificates of the form
\eqref{eq:farkas}. The unique surviving word is that of $\mathcal R_{u_0}$
for a shortest vector $u_0$ of $D$.

Hence $\Del(Q\circ g)=\mathcal R_{u_0}$, and $\Del(Q)=g\mathcal R_{u_0}=\mathcal
R_{gu_0}$. The normalization only decides which member of
the orbit of the $27$ triangulations $\mathcal R_u$ survives the search. It
cannot be omitted: the $27$ triangulations are equivalent under isometries of
$D$, so without it none of them could be excluded.
\end{proof}

Let now $\gamma(Q)\le\gstar$. By \eqref{eq:cut} and Lemma~\ref{lem:recognition},
after an integral affine change of coordinates $\Del(Q)$ refines $\Del(D)$. Since
$\gstar<\sqrt2$, Lemma~\ref{lem:words} gives $\Del(Q)=\mathcal R_u$ for a
shortest vector $u$. The vector $e_1$ is a shortest vector of
$D$. By Lemma~\ref{lem:refdata}(ii) there is an isometry $g$ of $D$ with
$ge_1=\pm u$, and then $\Del(Q\circ g)=g^{-1}\mathcal R_u=\mathcal R_{e_1}$ by
Lemma~\ref{lem:refdata}(iii). The form $Q\circ g$ has the same $\lambda$ and
$\mu$ as $Q$. Replacing $Q$ by $Q\circ g$, we may therefore assume
$\Del(Q)=\mathcal R_{e_1}$. We choose $e_1$ because, in the coordinates of
Lemma~\ref{lem:coords}, it represents the vector $(0,2)\in\R^5\times\R$ along
the axis scaled by $\alpha$ in $D_6^+(\alpha)$.

\section{The family \texorpdfstring{$D_6^+(\alpha)$}{D6+(alpha)} and the
equality case}\label{sec:simplex}

By the end of Section~\ref{sec:words} it remains to consider forms with Delone
triangulation $\mathcal R_{e_1}$. A family of lattices containing $\pc$ will
provide the candidate and the inequality for all such forms.
Cohn, Kumar and the second author \cite{CKS} introduced
\[
 D_n^+(\alpha)=\{(z_1,\ldots,z_{n-1},\alpha z_n): z\in D_n^+\},\qquad
 D_n^+=D_n\cup\bigl(\tfrac12(1,\ldots,1)+D_n\bigr),
\]
where $D_n=\{z\in\Z^n:\sum_iz_i\in2\Z\}$. For even $n$ these are lattices.
Their packing and covering radii are studied in \cite{AD}, as the case
$g=\tfrac12$ of a larger family of periodic point sets.

Lemma~\ref{lem:coords} identifies $\pc$ within the family.
Lemma~\ref{lem:simplex} gives the circumcentre and squared circumradius of
one simplex $S_*$. By Lemma~\ref{lem:orbit}, the images of $S_*$ under the
group $G$ belong to $\mathcal R_{e_1}$. Lemma~\ref{lem:bound} uses these
simplices to prove the sharp bound and characterize equality.

Put $s=\sqrt{798}$ and $t_*=4s/21-5$. Write the points of $\R^6$ as $(y,h)$ with
$y\in\R^5$ and $h\in\R$. In this section $e_1,\ldots,e_5$ are the unit vectors
of $\R^5$ and $\one=(1,1,1,1,1)$. For $t>0$ let
$q_t(y,h)=\|y\|^2+t h^2$, so that $D_6^+$ with the form $q_t$ is isometric to $D_6^+(\sqrt t)$. For a
positive definite quadratic form on $\R^6$, the quantities $\lambda$, $\mu$,
$\gamma$ and the Delone simplices are taken in this section with respect to the
lattice $D_6^+$. Let $G$ be the group of permutations and even sign changes of
the coordinates of $y$. It has order $1920$ and preserves $D_6^+$ and every
$q_t$.

\begin{lemma}\label{lem:coords}
The vectors
\[
 (0,2),\quad(\tfrac12\one,\tfrac12),\quad(e_5,1),\quad(e_4,1),\quad
 (\tfrac12\one-e_1,-\tfrac12),\quad(\tfrac12\one-e_1-e_2,\tfrac12)
\]
form a basis of $D_6^+$. In this basis the forms $3\|y\|^2+h^2$ and
$5\|y\|^2+3h^2$ have the Gram matrices $D$ and $R_1$ of \cite[\S11.4]{SV}.
Consequently $\pc$ is
similar to $D_6^+(\alpha_*)$ with $\alpha_*^2=t_*$, that is,
$\alpha_*=0.61704\ldots$, and $E_6^*$ is similar to $D_6^+(1/\sqrt3)$.
\end{lemma}
\begin{proof}
The six vectors lie in $D_6^+$, and their determinant has absolute value $1$,
the covolume of $D_6^+$; so they form a basis. The Gram matrix of $3\|y\|^2+h^2$ in this basis is checked entry by entry to be
the matrix $D$ in \eqref{eq:D}. For the second form note that
$3(5\|y\|^2+3h^2)-5(3\|y\|^2+h^2)=4h^2$. The first basis vector is $(0,2)$, so
$De_1$ is the vector of the inner products of $(0,2)$ with the basis vectors,
that is, twice the vector of their last coordinates. Hence the form $4h^2$ has
the Gram matrix $(De_1)(De_1)^\mathsf T$, and $5\|y\|^2+3h^2$ has the Gram
matrix $\tfrac13\bigl(5D+(De_1)(De_1)^\mathsf T\bigr)$. This is the matrix $R_1$
of \cite[\S11.4]{SV},
\[
 R_1=\begin{pmatrix}
 12&3&6&6&-3&3\\ 3&7&4&4&3&2\\ 6&4&8&3&1&4\\ 6&4&3&8&1&4\\ -3&3&1&1&7&3\\
 3&2&4&4&3&7
 \end{pmatrix}.
\]
Hence, for $x\ge0$, the form $(3+5x)q_t$ with $t=(1+3x)/(3+5x)$ has the Gram
matrix $D+xR_1$. The value $x=0$ gives $t=1/3$, and the parameter $x=(s-18)/79$
of $\pc$ in \cite[\S11.4]{SV} gives $t=t_*$. The forms $D+xR_1$ with $x\ge0$
thus correspond to $1/3\le t<3/5$.
\end{proof}

\begin{lemma}\label{lem:simplex}
Put
\[
 r(t)=\frac{21t^2-14t+13}{16},\qquad p_t=(p,-\tfrac12)\quad\text{with}\quad
 p=\bigl(\tfrac t2,\tfrac t2,\tfrac t2,\tfrac12,\tfrac34(1-t)\bigr).
\]
For every $t>0$ the simplex $S_*$ with vertices
\begin{equation}\label{eq:sstar}
 0,\quad(e_4,-1),\quad(\tfrac12\one,-\tfrac32),\quad
 (\tfrac12\one,\tfrac12),\quad
 (\tfrac12\one-e_i,-\tfrac12)\quad (1\le i\le3)
\end{equation}
has $q_t$-circumcentre $p_t$ and squared circumradius $r(t)$.
\end{lemma}
\begin{proof}
The seven points in \eqref{eq:sstar} lie in $D_6^+$, and the matrix of the
six nonzero vertices has determinant of absolute value $1$. Thus $S_*$ is a
simplex. Substituting each nonzero vertex $v$ gives
$2\langle p_t,v\rangle_{q_t}=q_t[v]$, so all seven vertices are equidistant
from $p_t$. Their common squared distance is $q_t[p_t]=r(t)$.
\end{proof}

\begin{lemma}\label{lem:orbit}
In the basis of Lemma~\ref{lem:coords}, $gS_*$ is a simplex of
$\mathcal R_{e_1}$ for every $g\in G$.
\end{lemma}
\begin{proof}
Consider the three triples of points of $D_6^+$
\[
 \{(\tfrac12\one,\tfrac12),(e_4,-1),(e_5,-1)\},\qquad
 \{(\tfrac12\one-e_i,-\tfrac12):i\le3\},\qquad
 \{0,(\tfrac12\one,-\tfrac32),(e_4+e_5,0)\}.
\]
Each triple has the centroid
$p_{1/3}=(\tfrac16,\tfrac16,\tfrac16,\tfrac12,\tfrac12,-\tfrac12)$. For the form
$3q_{1/3}$, whose Gram matrix in the basis of Lemma~\ref{lem:coords} is $D$,
all nine points have squared distance $2$ from $p_{1/3}$, two points of the same
triple have squared distance $6$, and two points of different triples have
squared distance $4$. These are hand computations.

The nine points are the vertices of a Delone cell of $D_6^+$
for $3q_{1/3}$, and the triples are its triangles. This is the one fact that
uses the program. Let $\phi(w)$ be the point with coordinates $w$ in the basis
of Lemma~\ref{lem:coords}. Cell $21$ in the zero-based ordering of
\texttt{refinement\_model.py} stores its triangles as vectors $w=3(x-c)$, where
$c$ is its centre. The program \texttt{verify\_refinements.py} checks that
$w\mapsto p_{1/3}-\phi(w)/3$ maps its three triangles onto the three triples, in
this order. On the vertices $x$ of the cell this is the map
$x\mapsto p_{1/3}+\phi(c)-\phi(x)$. If $x_0$ is the vertex that is mapped to $0$,
then $p_{1/3}+\phi(c)=\phi(x_0)$, so the map is $x\mapsto\phi(x_0-x)$. It takes
$D$ to $3q_{1/3}$ and $\Z^6$ onto $D_6^+$, so it maps Delone cells to Delone
cells and triangles to triangles.

In the basis of Lemma~\ref{lem:coords} the vector $e_1$ is
$(0,2)$, and for $3q_{1/3}$ its inner product with $x-p_{1/3}$ is $2h+1$ if
$x=(y,h)$. So the condition of Lemma~\ref{lem:refdata}(iii) for $u=e_1$ selects
the middle triple, whose points have $h=-\tfrac12$, the height of the centre.
The program confirms this choice in the word of $\mathcal R_{e_1}$. The simplex
$S_*$ consists of this triple, the edge $\{(\tfrac12\one,\tfrac12),(e_4,-1)\}$
of the first triple and the edge $\{0,(\tfrac12\one,-\tfrac32)\}$ of the third.
Hence it is a simplex of $\mathcal R_{e_1}$.

Every $g\in G$ preserves $D_6^+$, the form $3q_{1/3}$ and the vector $(0,2)$.
In the basis of Lemma~\ref{lem:coords} it is therefore an isometry of $D$ that
fixes $e_1$. So $g\mathcal R_{e_1}=\mathcal R_{e_1}$ by
Lemma~\ref{lem:refdata}(iii), and $gS_*$ is a simplex of $\mathcal R_{e_1}$.
\end{proof}

\begin{lemma}\label{lem:bound}
Let $Q$ be a positive definite form for which every $gS_*$, $g\in G$, is a
Delone simplex. Then $\gamma(Q)\ge\gstar$, with equality only if $Q$ is
proportional to $q_{t_*}$.
\end{lemma}
\begin{proof}
Let $\bar Q=|G|^{-1}\sum_{g\in G}Q\circ g$. Averaging over the even sign changes
removes all off-diagonal entries of $Q$, because for each of them there is an
even sign change that reverses its sign. Averaging over the permutations makes
the first five diagonal entries equal. So $\bar Q=b\,q_\tau$ for some
$b,\tau>0$.

Let $a_*$ be the barycentric weights of $p_{t_*}$ in $S_*$. By
Lemma~\ref{lem:simplex}, the $q_\tau$-circumcentre of $S_*$ is $p_\tau$ and its
squared circumradius is $r(\tau)$, for every $\tau>0$, whether or not $S_*$ is a
Delone simplex of $q_\tau$. So \eqref{eq:moment} gives
\[
 M_{q_\tau}(a_*)=r(\tau)-q_\tau[p_\tau-p_{t_*}]
 =r(\tau)-\frac{21}{16}(\tau-t_*)^2=\frac{\gstar^2}{16}(\tau+5).
\]
Both sides of the last equality are linear in $\tau$. Comparing
coefficients, it amounts to
$42t_*-14=\gstar^2$ and $13-21t_*^2=5\gstar^2$. Both follow from
$t_*=4s/21-5$, $s^2=798$ and $\gstar^2=8s-224$: the first is $8s-224$ on both
sides, and $21t_*^2=\tfrac{16}{21}s^2-40s+525=1133-40s$.

For $g\in G$ the simplex $gS_*$ is a Delone simplex of $Q$, so its moment for
$Q$ with the weights $a_*$ is at most $\mu(Q)$. This moment equals the moment
$M_{Q\circ g}(a_*)$ of $S_*$ for the form $Q\circ g$, and for fixed vertices and
weights the moment is linear in the form. The vectors $g(\tfrac12\one,\tfrac12)$
are nonzero lattice vectors, so $\lambda(Q)$ is at most the value of $Q$ at each
of them. Averaging both inequalities over $g$ gives
\begin{equation}\label{eq:sharp}
 \mu(Q)\ge M_{\bar Q}(a_*)=\frac{b\,\gstar^2}{16}(\tau+5),\qquad
 \lambda(Q)\le\bar Q[(\tfrac12\one,\tfrac12)]=\frac{b(\tau+5)}4.
\end{equation}
Hence $\gamma(Q)^2=4\mu(Q)/\lambda(Q)\ge\gstar^2$. This is the symmetry
reduction of \cite[Proposition~9.2]{SV}, carried out with a single simplex and
fixed weights. That proposition shows that it suffices to minimize over
invariant forms, but it does not give uniqueness.

So far we have used the symmetry of $\bar Q$ to obtain the
bound. We now show that equality forces the original form $Q$ to have the same
symmetry.
If equality holds, both inequalities in \eqref{eq:sharp} are equalities. The
values of $Q$ at the vectors $g(\tfrac12\one,\tfrac12)$ are at least
$\lambda(Q)$, and their average is $\lambda(Q)$, so all of them are equal to
$\lambda(Q)$. These vectors are the $(\tfrac12\varepsilon,\tfrac12)$ for
$\varepsilon$ in the even-sign subgroup
$G_0=\{\varepsilon\in\{\pm1\}^5:\prod_i\varepsilon_i=1\}$ of $G$. Writing
$Q=(Q_{ij})$, we have
\[
 4\,Q[(\tfrac12\varepsilon,\tfrac12)]
 =\sum_{i=1}^6Q_{ii}+2\sum_{i<j\le5}Q_{ij}\,\varepsilon_i\varepsilon_j
  +2\sum_{i\le5}Q_{i6}\,\varepsilon_i ,
\]
and this is constant on $G_0$. The constant character $1$, the
five $\varepsilon_i$ and the ten $\varepsilon_i\varepsilon_j$ ($i<j$) are
orthonormal for the uniform average on $G_0$. Indeed, the product of two
different characters in this list involves between one and four signs.
Flipping one sign in the product and one outside it reverses its value, so
its average is zero. Taking the inner product of the displayed identity with
$\varepsilon_i\varepsilon_j$ gives $0=2Q_{ij}$ for $i<j\le5$, and taking it
with $\varepsilon_i$ gives $0=2Q_{i6}$ for $i\le5$. Thus
$Q=\operatorname{diag}(\beta_1,\ldots,\beta_6)$.

Equality in the first inequality of \eqref{eq:sharp} implies equality in every
moment inequality that was averaged. So for each $g$ the moment of $gS_*$ with
the weights $a_*$ equals $\mu(Q)$, which is at least the squared circumradius of
$gS_*$. By \eqref{eq:moment}, $gp_{t_*}$ is then the $Q$-circumcentre of $gS_*$.
For $g=1$, equidistance of
$(\tfrac12\one,\tfrac12)$ and $(\tfrac12\one-e_1,-\tfrac12)$ from $p_{t_*}$
gives $\beta_6=t_*\beta_1$.
For $i\le5$ let $g\in G$ be a permutation with $g(1)=i$. The
vertices of $gS_*$ include $(\tfrac12\one,\tfrac12)$ and
$(\tfrac12\one-e_i,-\tfrac12)$, and the $i$-th coordinate of its circumcentre
$gp_{t_*}$ is $t_*/2$. The same computation gives $\beta_6=t_*\beta_i$.
Thus $Q$ is proportional to $q_{t_*}$.
\end{proof}

\begin{proof}[\normalfont\bfseries Proof of
\hyperlink{th:main}{the main theorem}]
Let $Q$ be a positive definite form with $\gamma(Q)\le\gstar$. By \eqref{eq:cut}
it satisfies, after scaling, the hypotheses of Lemma~\ref{lem:recognition}. By
the end of Section~\ref{sec:words} and Lemma~\ref{lem:coords}, we may choose
coordinates in which the lattice is $D_6^+$ and $Q$ has the Delone triangulation
$\mathcal R_{e_1}$. By Lemma~\ref{lem:orbit}, every $gS_*$ is then a Delone
simplex of $Q$, and Lemma~\ref{lem:bound} gives $\gamma(Q)\ge\gstar$, with
equality only if $Q$ is proportional to $q_{t_*}$, that is, only for lattices
similar to $\pc$. Conversely, $\gamma(\pc)=\gstar$ by \cite[Theorem~11.10]{SV}.
\end{proof}

\section{Outlook: dimension seven}\label{sec:outlook}

We have also tried to apply the approach of this paper to dimension
seven. The known record values for lattices in dimension seven are larger
than $\sqrt2$. Consequently, at the current record threshold, the argument in
Section~\ref{sec:simplices}, which begins with the strict inequality
$\lambda(Q)>2$ at covering radius one, does not directly apply. In
particular, the reduction to unimodular Delone simplices would require
new arguments. We have not completed a recognition and exclusion proof
in that dimension.

We have found a seven-dimensional lattice with packing-covering
ratio $1.494940534193\ldots$. The previous lattice record was $1.494983$
(rounded), for $L_7^{\mathrm{pc}}$ \cite[Table~5, p.~15]{Sch}. The
seven-dimensional lattice of \cite{LZ}, with ratio $1.5158\ldots$, improves the
value for $E_7^*$, but not this record. The Gram matrix of the new lattice
belongs to the three-parameter family
{\setlength{\jot}{0pt}
\[
 Q(\xi)=\begin{pmatrix}
 1&\kappa_1&-\kappa_1&\kappa_2&\kappa_3&\kappa_4&\kappa_5\\
 \kappa_1&1&\kappa_2&-\kappa_3&\kappa_6&\kappa_1&\xi_2\\
 -\kappa_1&\kappa_2&1&\xi_1&\kappa_2&-\kappa_3&\kappa_7\\
 \kappa_2&-\kappa_3&\xi_1&1&-\kappa_3&-\kappa_4&-\xi_2\\
 \kappa_3&\kappa_6&\kappa_2&-\kappa_3&1&\xi_1&\xi_2\\
 \kappa_4&\kappa_1&-\kappa_3&-\kappa_4&\xi_1&1&\xi_3\\
 \kappa_5&\xi_2&\kappa_7&-\xi_2&\xi_2&\xi_3&1
 \end{pmatrix},\qquad
 \begin{aligned}
 \kappa_1&=\xi_1/2-\xi_2-1/2,\\
 \kappa_2&=\xi_1/2+\xi_3-1/2,\\
 \kappa_3&=\xi_1-\xi_2+\xi_3,\\
 \kappa_4&=-\xi_1/2+\xi_2-2\xi_3+1/2,\\
 \kappa_5&=-\xi_1/2-1/2,\\
 \kappa_6&=-\xi_1-\xi_2-\xi_3,\\
 \kappa_7&=-\xi_1/2-\xi_2-\xi_3-1/2,
 \end{aligned}
\]}%
where $\xi=(\xi_1,\xi_2,\xi_3)$. It is $Q(\xi_*)$ with
$\xi_*\approx(-0.2387783078,\,-0.2870906707,\,0.2852090550)$.
Its minimum is $\lambda(Q(\xi_*))=1$, attained by $20$ pairs of
vectors, and its squared covering radius is $\mu(Q(\xi_*))\approx0.5587118002$.
We will present the construction and its verification separately.
The global lattice packing-covering problem in dimension seven remains open.

\bigskip
\noindent\textsc{Sven Ahrend}, Universit\"at Rostock, Institute of Mathematics,
18051 Rostock, Germany\\
\textit{Email address}: \texttt{sven.ahrend@uni-rostock.de}

\medskip
\noindent\textsc{Achill Sch\"urmann}, Universit\"at Rostock, Institute of
Mathematics, 18051 Rostock, Germany\\
\textit{Email address}: \texttt{achill.schuermann@uni-rostock.de}
\end{document}